\documentclass[preprint,12pt,fleqn]{elsarticle}
\usepackage{amssymb}
\usepackage{amsmath}
 \usepackage{amsthm}

\journal{Indag. Math.}
\newtheorem{theorem}{Theorem}
\newtheorem{lemma}[theorem]{Lemma}

\def\inv{^{-1}}

\begin{document}
\begin{frontmatter}
\title {Alternatives to discrepancy in the Three-gap Theorem}  
\author[1]{J.N. Ridley}
\ead{james@ridley.za.net}
\affiliation[1]{organization={University of the Witwatersrand, Johannesburg (retired)},
            addressline={122 Lancaster Avenue, Craighall Park}, 
            city={Johannesburg},
            postcode={2196}, 
            country={South Africa}}

\begin{abstract}
It is well known that when the multiples from~$0$ to~$m$ of a fixed real number~$\alpha$ are reduced modulo~$1$, then the $m\!+\!1$~gaps or intervals between successive ones are of at most three different lengths. It is also understood that, in some sense, the multiples of the golden mean provide the most consistent gaps. Peter Sarnak defined the discrepancy of the gaps for each~$m$ and used its upper limit ($\limsup$)  as $m\to\infty$ as a measure of this consistency. He conjectured the value of the upper limit of discrepancies for the golden mean, and that it was no greater than the upper limit for any other irrational number.  Mozzochi~\cite{moz} proved Sarnak's conjecture, and Stier~\cite{sti} determined all numbers whose discrepancy has the same supremum as the golden mean.  We here define alternative measures of dispersion of the gap lengths, and show that they generally confirm the optimality of the golden mean, with respect not only to the upper limit, but also to the lower limit ($\liminf$).
\end{abstract}



\end{frontmatter}

\section*{Introduction}
For a real number~$\alpha$, Sarnak 
defined the {\bf discrepancy} of the set of fractional parts of the multiples $0,\alpha,\dots, m\alpha$ to be $m\!+\!1$ times the largest gap between successive members of the set (including the gap between the largest fractional part and~$1$), that is, the product of the number of gaps and the largest gap. Since the sum of the gaps is equal to~$1$, the effect of multiplying by the number of gaps is to normalize the gaps by making their {\em  mean} equal to~$1$, irrespective of the number of gaps. 
The discrepancy can then be viewed as~$1$ plus the difference between the largest of  the normalized gaps and their mean. This is clearly a measure of dispersion, and explains the interpretation of smaller discrepancy as meaning tighter clustering of the normalized gaps.

However, since discrepancy does not take into account the smaller gaps, an alternative measure of dispersion is the familiar one {\bf range}, which is the difference between the largest and smallest gaps. A second alternative is the most important practical measure of dispersion, namely the {\bf variance} of the normalized gaps. The third alternative that will be considered takes a different viewpoint: instead of treating the gaps as values of a random variable, with probabilities given by their relative multiplicities, it considers the (unnormalized) gaps, which are positive numbers with sum equal to~$1$, as being the values of a probability mass function. In this context, the standard measure of dispersion is Shannon's {\bf entropy} \cite{sha}, with higher entropy corresponding to more equal probabilities (which in this case are the gaps). In practice, since the maximum entropy for $m\!+\!1$ gaps is $\log(m+1)$, it is convenient to remove the dependence on~$m$ by considering the difference between the actual entropy and the maximum possible for that number of gaps.

These three alternatives will be considered in turn, with figures illustrating typical behaviour, and asymptotic results similar to those for discrepancy obtained, considering lower limits as well as upper ones. Understandably, the results generally confirm the optimality of the golden mean. In passing, an alternative proof of Sarnak's conjecture is given. Finally, a fourth measure of dispersion, which arose in a different context, is also discussed, and the conclusion contains some suggestions for further investigation.

\section*{Notation and definitions}
We start with some notation and definitions from continued fractions, most of which are standard. If $\alpha$ is a real number, then $q_0=\lfloor\alpha\rfloor$ and $\alpha_0=\alpha-q_0$. For $n\ge0$, $q_{n+1}=\lfloor\alpha_n\inv\rfloor$ and 
\begin{equation} 
\alpha_{n+1} =\alpha_n\inv-q_{n+1}, 
\label{eq: recrela}
\end{equation}
unless $\alpha_n=0$, in which case the process terminates and $\alpha$ is rational. The natural  numbers $q_1, q_2,\dots$ are called the {\bf partial quotients} of the continued fraction expansion. Then sequences $h_0,h_1,\dots$  and $k_0,k_1,\dots$  are defined recursively as follows:
\par\vspace{-18pt}
\begin{align}
&h_0=q_0,\, h_1=q_0+1, \mbox{ and }h_{n+1}=h_{n-1}+q_{n+1}h_n \mbox{ for }n\ge 1;\nonumber\\
&k_0=1,\, k_1=q_1, \mbox{ and }k_{n+1}=k_{n-1}+q_{n+1}k_n\mbox{ for }n\ge 1. \nonumber
\end{align}
It is consistent with these definitions to define $h_{-1}=1$ and $k_{-1}=0$. The rational numbers $h_n/k_n$ (for $n\ge0$) are called the {\bf (total) convergents} to $\alpha$. If~$ \alpha$ is irrational, then the convergents tend to~$\alpha$ as $n\to\infty$;  if~$\alpha$ is rational and the sequence terminates, then the last convergent is equal to~$\alpha$. 

The {\bf golden mean} $\varphi=\frac12(1+\sqrt5)$ satisfies $\varphi\inv=\varphi-1$, and has all its partial quotients equal to~$1$. The numerators and denominators of its convergents are  Fibonacci numbers $F_n$, where $F_0=0$, $F_1=1$, and $F_n=F_{n-1}+F_{n-2}$ for $n\ge 2$.

Irrational numbers $\alpha$ and $\alpha^\star$ are said to be {\bf asymptotically equivalent}, written $\alpha\asymp\alpha^\star$, if there exists an integer~$p$ such that $q_n=q^\star_{n+p}$ for all~$n$ sufficiently large. Equivalently, $\alpha\asymp\alpha^\star$ if and only if there exist integers~$n$ and~$p$ such that $\alpha_n=\alpha^\star_{n+p}$.  In particular, $\alpha\asymp\varphi$ if and only if $q_n=1$ for all~$n$ sufficiently large.

Finally, two other definitions, some consequences and an elementary but useful lemma:
\begin{equation}
\varepsilon_n=\alpha_0\alpha_1\dots\alpha_{n-1}= (-1)^{n-1}(k_{n-1}\alpha-h_{n-1})\mbox{ and  }\beta_{n+1}=\frac{k_{n}}{k_{n+1}},\nonumber
\end{equation}
giving $\varepsilon_{n+1}=\varepsilon_n\alpha_n$ and 
\begin{equation}
\beta_{n+1}\inv=q_{n+1}+\beta_{n}, \label{eq: beteps}
\end{equation}
which, together with the other recurrence relation~(\ref{eq: recrela}), implies that 
\begin{equation}
 \alpha_n\inv+\beta_n=\alpha_{n+1}+q_{n+1}+\beta_n=\alpha_{n+1}+\beta_{n+1}\inv,
\label{eq: alpinvbet}
\end{equation}

 Another consequence is that if~$\alpha_n$ (and therefore also~$q_n$) is constant for all~$n$ sufficiently large, say  $q_n=d$, then 
\begin{equation}
\alpha_n=\tfrac12(-d+\sqrt{d^2+4\mathstrut})\mbox{ for large }n,
\label{eq: gamma}
\end{equation}
and $\beta_n$ tends to the same limit as $n\to\infty$.
\begin{lemma} If $a,b,c,d$ are real numbers with~$c\ne0$, then the expression $(a+bx)/(c+dx)$ is monotonic over any finite closed interval not containing the point $x=-c/d$, and therefore attains its extreme values at the endpoints of  the interval.
\end{lemma}

\section*{The Three-gap Theorem}
If $\alpha$ is rational, then it is equal to $h_{n}/k_{n}$ for some~$n$, and for $m\ge k_{n}$ the gaps are all of length $1/k_{n}$, which is not of interest. We assume therefore that $\alpha$ is irrational, and partition the natural numbers at the points $k_n+k_{n-1}$ for $n=0,1,2,\dots$ (where $k_0+k_{-1}=1$, as remarked above). The  {\bf wave} from $k_n+k_{n-1}$ to $k_{n+1}+k_{n}$ is then easily seen to be of length $q_{n+1}k_n$, and will be viewed as being made up of~$q_{n+1}$ {\bf ripples} of length~$k_n$. Thus if the number of gaps $m\!+\!1$ lies in the $n$-th wave, then it can be written uniquely in the form 
\begin{equation} m+1 = k_{n-1}+(i+1)k_{n}+j,\mbox{ for } 0\le i \le q_{n+1}-1\mbox{ and }0\le j\le k_n-1,\nonumber\end{equation}
where~$i$ determines the ripple and~$j$ deternines the position in that ripple. Naturally, putting $j=k_n$ gives the same value as replacing~$i$ by $i+1$ and putting $j=0$, and putting $i=q_{n+1}$ gives the same value as replacing $n$ by $n+1$ and putting $i=0$.

\begin{theorem}{\rm  (Three Gap Theorem)  \cite{sla}} Suppose $\alpha$ is an irrational number and  $k_n+k_{n-1}\le m+1< k_{n+1}+k_{n}$, with the notation above. Then the sizes and multiplicities of the $m\!+\!1$ gaps defined by the fractional parts of the multiples $0\alpha,\dots, m\alpha$ are as follows:
\begin{center}\begin{tabular}{c|c|c}
type&gap  &multiplicity\\
\hline
$1$&$\varepsilon_{n}-i\varepsilon_{n+1}$ &$k_n-j$\\
$2$&$\varepsilon_{n}-(i+1)\varepsilon_{n+1}$ &$j$\\
$3$& $\varepsilon_{n+1}$ &$k_{n-1}+ik_n+j$.
\end{tabular}\end{center}
\end{theorem}
The proof is obtained from the fact that, for every extra point of subdivision, one gap of type~$1$  (the largest) is split into one of type~$2$ and one of type~$3$. From the sum of the gaps when $i=j=0$, it follows that  
\begin{equation}
1=k_n\varepsilon_n+k_{n-1}\varepsilon_{n+1}=k_n\varepsilon_n(1+\alpha_n\beta_n).
\label{eq: knepsn}
\end{equation}

Note that there are only two gaps (types~1 and~3) whenever $j=0$, that is, at the beginning of each ripple.  In general, the largest gap is type~1, and the smallest is type~3. However, when $i= q_{n+1}-1$ and $j>0$ (after the beginning of the last or only ripple), the type~2 gap is 
\begin{equation}\varepsilon_{n}-q_{n+1}\varepsilon_{n+1}=\varepsilon_{n+1}(\alpha_n^{-1}-q_{n+1})=\varepsilon_{n+1}\alpha_{n+1}=\varepsilon_{n+2},\nonumber\end{equation} which is smaller than the type~3 gap $\varepsilon_{n+1}$.

The proofs are of similar form, first expressing the relevant measure of dispersion for the $n$-th wave in terms of the variables~$i$ and~$j$, using the parameters~$\alpha_n$ and $\beta_n$. The quantities~$q_{n+1}$ and~$k_n$ appear only as bounds for the variables~$i$ and~$j$ respectively. In the proofs, the irrational numbers~$\alpha$ may be considered separately, as follows, in terms of their sequences of partial quotients $(q_1,q_2,\dots)$:\\ \vspace{-10pt}
\begin{itemize}
\item[ ]  Class $1$: $\lim q_n=1$ (that is, $q_n=1$ for all~$n$ sufficiently large). In this class, $\alpha\asymp\varphi$.
\item[ ] Class $2.1$: $\liminf q_n=1$ and $\limsup q_n=2$ (that is, $q_n\le2$ for all~$n$ sufficiently large, and both $q_n=1$ and $ q_n=2$ occur for infinitely many values of~$n$).
\item[ ] Class $2.2$: $\lim q_n=2$ (that is, $q_n=2$ for all~$n$ sufficiently large). In this class, $\alpha_n\asymp\sqrt2-1$.
\item[ ] Class $3$: $\limsup q_n\ge3$ (that is, $q_n\ge3$  for infinitely many values of~$n$).
\end{itemize}

Figures~$1$--$4$ show values of the different measures of dispersion for
(a)~ $\alpha=\varphi\inv$, during the four waves $5\le n\le8$ (with one ripple each), where $13\le m+1<89$, and (b)~ for $ \alpha=e\inv$, during the one wave $n=5$ (with four ripples), where $30\le m+1<106$. Points for all values of $m\!+\!1$ are indicated with dots~($\cdot$), and points where there are only two gaps (at the beginning of each ripple) are highlighted with circles~($\circ$).

\section*{Discrepancy and Sarnak's conjecture}
In the $n$-th wave, the discrepancy for $m\!+\!1$ gaps is $m\!+\!1$ times the largest gap, that is,
\begin{align}
(k_{n-1}+(i+1)k_{n}+j)(\varepsilon_{n}-i\varepsilon_{n+1})
&=k_n\varepsilon_{n}(\beta_n+i+1+j/k_n)(1-i\alpha_n)\nonumber\\
&=\frac{(\beta_n+i+1+j/k_n)(1-i\alpha_n)}{1+\alpha_n\beta_n},
\label{eq: dsc}
\end{align}
using (\ref{eq: knepsn}). The discrepancy increases linearly with~$j$ over each ripple (where~$i$ is constant), and is quadratic in~$i$ over each wave,  
with a jump discontinuity on the left at the beginning of each ripple, if~$j/k_n$ is regarded as a real variable~$x$ over the interval $0\le x<1$.\\ 
\begin{figure} [htb]
\hspace*{\fill}
\includegraphics[width=0.4\textwidth]{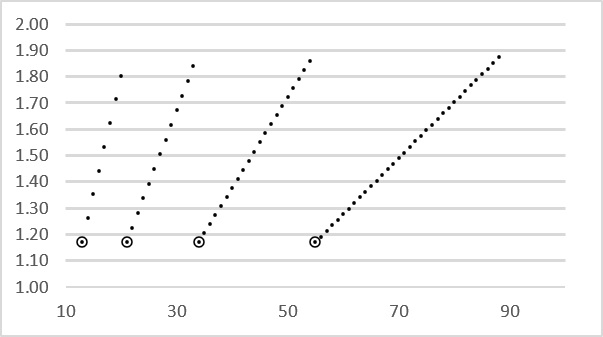}\hfill
\includegraphics[width=0.4\textwidth]{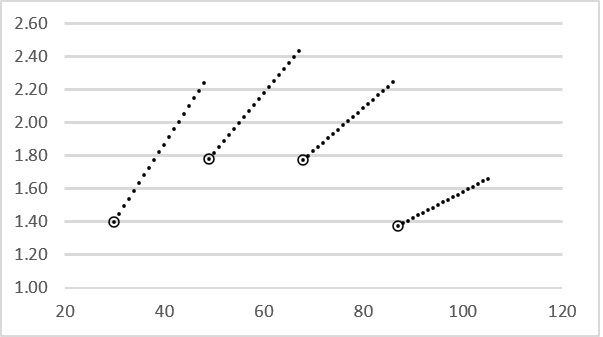}
\hspace*{\fill}
\caption{Discrepancy for (a)~$\alpha=\varphi\inv$ (four waves) and (b)~$\alpha=e\inv$ (four  ripples)}
\label{fig: discrepancy}
\end{figure}
 
\begin{theorem}
{\rm (Sarnak's conjecture)  \cite{gvl, moz}.}   For the golden mean~$\varphi$,  the supremum and the upper limit of the discrepancy are both equal to $1+2/\sqrt5\approx 1.894427$.\\
If $\alpha\asymp\varphi$, then the upper limit of the discrepancy is also $1+2/\sqrt5$.\\
If $\alpha\asymp\varphi$, then the lower limit of the discrepancy is equal to $(1+\varphi)/\sqrt5\approx 1.170820$.\\
If $\alpha\not\asymp\varphi$, then the upper limit of the discrepancy is greater than~$2$.
\end{theorem}
\begin{proof}  
If $\alpha=\varphi$, then $q_n=1$ for all~$n$, so in~(\ref{eq: dsc}) we have $i=0$ and $k_n=F_{n+1}$ and $\varepsilon_n=\varphi^{-n}$. The $n$-th wave $k_n+k_{n-1}\le m+1 <k_{n+1}+k_n$ (consisting of a single ripple)  therefore becomes $F_{n+2}\le m+1=F_{n+2}+j<F_{n+3}$, and the discrepancy~(\ref{eq: dsc}) simplifies to
$(F_{n+2}+j)\varphi^{-n}$ ,
with its maximum value at $j=k_n-1=F_{n+1}-1$. The maximum discrepancy for this range of values of~$m$ is therefore
\begin{align}
(F_{n+2}+F_{n+1}-1)\varphi^{-n}&=(F_{n+3}-1)\varphi^{-n} \nonumber\\
&=\frac{\varphi^{n+3}-(-1)^{n+3}\varphi^{-n-3}}{\sqrt5}\varphi^{-n}-\varphi^{-n}\nonumber\\
&=\frac{\varphi^{3}}{\sqrt5}-\varphi^{-n}\Big(1-(-1)^n\frac{\varphi^{-n-3}}{\sqrt{5}}\Big)\\
&<\frac{\varphi^{3}}{\sqrt5}=1+\frac{2}{\sqrt5}.\nonumber
\end{align}
By taking all values of $n\ge1$, this covers all values of $m+1\ge F_3=2$, that is, all $m\ge1$, as required. It is also clear that the second term of~(\theequation)  tends to zero as $n\to\infty$, so the supremum of the discrepancy is also the upper limit.

If $\alpha\asymp\varphi$, then, for all~$n$ sufficiently large, $q_n=1$, so $i=0$, and $\alpha_n=\varphi\inv$. In addition, $\beta_n\to\varphi\inv$ as $n\to\infty$. The maximum discrepancy in the sole ripple in each wave again occurs at the end, when $j=k_n-1$, and using~(\ref{eq: dsc}) is equal to 
\begin{equation}\frac{\beta_n+2-k_n\inv}{1+\alpha_n\beta_n}=\frac{\beta_n+2-k_n\inv}{1+\varphi\inv\beta_n}.\nonumber\end{equation}
Since $\beta_n\to\varphi\inv$ and $k_n\inv\to0$, it follows that the limit of this expression is $(\varphi\inv+2)/(1+\varphi^{-2})$ which equals $1+2/\sqrt5$, as before. 

For the lower limit when $\alpha\asymp\varphi$, note that for all~$n$ sufficiently large, as above, there is only one ripple in the $n$-th wave. It follows that
the minimum discrepancy  occurs when $j=0$ and is equal to $(\beta_n+1)/(1+\alpha_n\beta_n)$, which tends to 
\begin{equation}
(\varphi\inv+1)/(1+\varphi^{-2})=(1+\phi)/\sqrt5.\nonumber
\end{equation} 

Next, if $\alpha\not\asymp\varphi$, then there are infinitely many values of~$n$ for which $q_{n+1}\ge2$, that is, $\alpha_n<\frac12$. For any such~$n$, the discrepancy~(\ref{eq: dsc}) at the end of the first ripple, where $i=0$ and $j=k_n-1$, is again equal to
\begin{equation}\frac{\beta_n+2-k_n\inv}{1+\alpha_n\beta_n} =2+\frac{\beta_n-2\alpha_n\beta_n-k_n\inv}{1+\alpha_n\beta_n}
=2+\frac{\beta_n(1-2\alpha_n-k_{n-1}\inv)}{1+\alpha_n\beta_n},\nonumber\end{equation}
since $k_{n-1}=\beta_n k_n$. Thus the discrepancy at this point is greater than~$2$ if and only if $\alpha_n<\frac12(1-k_{n-1}\inv)$,
which is certainly true if $\alpha_n<\frac13$ and $k_{n-1}\ge3$. 
Otherwise, if $\frac12(1-k_{n-1}\inv)<\alpha_n<\frac12$, then
\begin{equation}2<\alpha_n\inv=q_{n+1}+\alpha_{n+1}<\frac{2k_{n-1}}{k_{n-1}-1}=2+\frac{2}{k_{n-1}-1},\nonumber\end{equation}
from which it follows that $q_{n+1}=2$ and $\alpha_{n+1}<2/(k_{n-1}-1)$. Thus, if $k_{n-1}\ge7$, then $\alpha_{n+1}<\frac13$, and the discrepancy at the end of the first ripple of the next wave will be greater than~$2$. By letting $n\to\infty$ through this set of values of~$n$, it follows that the upper limit of the discrepancy is greater than~$2$.
\end{proof} 
 
Unfortunately, however, there are values of $\alpha\not\asymp\varphi$ for which the lower limit of the discrepancy is greater than  
the value when $\alpha\asymp\varphi$. For example, from~(\ref{eq: gamma}) with~$d=2$, if $\alpha=\sqrt2-1$ (for which $q_n=2$ for all~$n$ and for which $\alpha_n=\alpha$ and $\beta_n\to\alpha$), then the minimum discrepancy again occurs when $i=j=0$ and is equal to $(\beta_n+1)/(1+\alpha_n\beta_n)$,  which tends to $(1+\alpha)/(1+\alpha^2)=\frac12(\sqrt2+1)\approx1.207107$. This is in contrast to the three other measures of dispersion, for which it will be shown that the interval between lower and upper limits for $\alpha\asymp\varphi$ is contained within the interval for~$\alpha\not\asymp\varphi$.

In~\cite{sti}, Zachary Stier obtains absolute results, rather than asymptotic ones, by determining the~$16$ numbers~$\alpha$ in the interval~$(0,1)$ that resemble ~$\varphi\inv$ in having $1+2/\sqrt5$ as the supremum of the discrepancy, as well as the upper limit. They are necessarily asymptotically equivalent to~$\varphi$ and occur in eight complementary pairs $\{\alpha, 1\!-\!\alpha\}$.

\section*{Range}
The (normalised) range for $m\!+\!1$ gaps is $m\!+\!1$ times the difference between the largest and smallest gaps, that is,
\begin{align}
(k_{n-1}&+(i+1)k_{n}+j)(\varepsilon_{n}-(i+1)\varepsilon_{n+1})\nonumber\\
&=k_n\varepsilon_{n}(i+1+\beta_n+j/k_{n})(1-(i+1)\alpha_n),\nonumber\\
&=\frac{(i+1+\beta_n+j/k_{n})(1-(i+1)\alpha_n)}{1+\alpha_n\beta_n},
\label{eq: rangea}
\end{align}
except after the beginning of the last or only ripple in the wave (when $i=q_{n+1}-1$ and $j>0$). For these values, the largest gap is $\varepsilon_{n+1}+\varepsilon_{n+2}$ and 
smallest gap (of type~2, not type~3) is $\varepsilon_{n+2}$, so the difference is $\varepsilon_{n+1}$, and the normalised range is 
\begin{align}(k_{n-1}+q_{n+1}k_{n}+j)\varepsilon_{n+1}&=k_n\varepsilon_{n}(q_{n+1}+\beta_{n}+j/k_n)\alpha_n\nonumber\\
&=\frac{\alpha_n(q_{n+1}+\beta_{n}+j/k_n)}{1+\alpha_n\beta_n}.
\label{eq: rangeb}\end{align}
Note that at the beginning of the last or only ripple (when $i=q_{n+1}-1$ and $j=0$), the type~2 gap has multiplicity zero, so the smallest gap is, as usual, the one of type~3, and formula~(\ref{eq: rangea}) applies.
As with discrepancy, the range increases linearly with~$j$ over each ripple (where~$i$ is constant), and is quadratic in~$i$ over each wave.
The only difference is that, as just explained,  there are  jump discontinuities on both left and right at the beginning of the last or only ripple in the wave. 

\begin{figure} [thb]
\hspace*{\fill}
\includegraphics[width=0.4\textwidth]{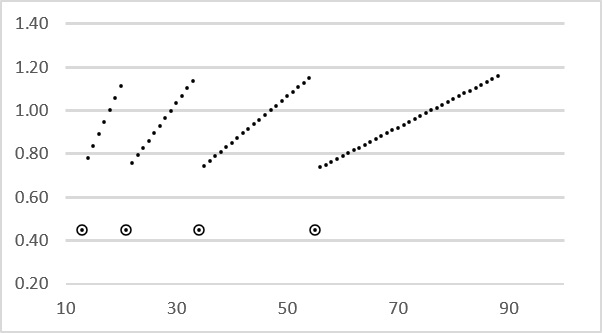}\hfill
\includegraphics[width=0.4\textwidth]{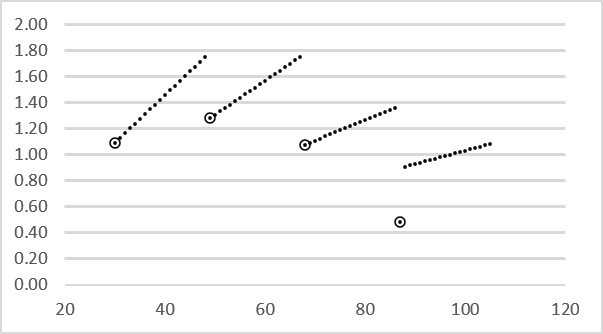}
\hspace*{\fill}
\caption{Range for (a)~$\alpha=\varphi\inv$ (four waves) and (b)~$\alpha=e\inv$ (four ripples)}
\label{fig: range}
\end{figure}

We can now show that the range of an irrational number~$\alpha$ is asymptotically more narrowly bounded when $\alpha\asymp\varphi$ than otherwise.
\begin{theorem}
If $\alpha\asymp\varphi$, then the upper limit of the range is $(1+\varphi)/\sqrt5\approx1.170820$ and the lower limit is $1/\sqrt{5}\approx 0.447214$ .\\
 If $\alpha\not\asymp\varphi$, then the upper limit of the range is at least~$20/17\approx1.176471$ and the lower limit is at most $\frac37\approx 0.428571$.\\
\end{theorem}  
\begin{proof}
 If $\alpha\asymp\varphi$, then for all~$n$ sufficiently large $q_n=1$, so in the above expressions $i=0$, while $\alpha_n=\varphi\inv$ and $\beta_n\to\varphi\inv$. 
Since there is only one ripple in each wave, we see from  (\ref{eq: rangeb}) that the maximum value in each wave (when $j=k_n-1$) is 
\begin{equation}\frac{(1+\beta_{n}+1-k_n\inv)\alpha_n}{1+\alpha_n\beta_n}\to \frac{(2+\varphi\inv)\varphi\inv}{1+\varphi^{-2}}=\frac{1+\varphi}{\varphi+\varphi\inv}=\frac{1+\varphi}{\sqrt5}.\nonumber\end{equation}
The minimum  value of the range in each wave (when $j=0$) is, using (\ref{eq: rangea}), equal to
\begin{equation}\frac{(1+\beta_n)(1-\alpha_n)}{1+\alpha_n\beta_n}\to \frac{1-\varphi^{-2}}{1+\varphi^{-2}}=\frac{\varphi-\varphi\inv}{\varphi+\varphi\inv}=\frac1{\sqrt5}, \mbox{ as required.}\nonumber\end{equation}
If $\alpha\not\asymp\varphi$, then for infinitely many values of~$n$ we have $q_{n+1}\ge2$, that is, $\alpha_n<\frac12$. For these values of~$n$, the range at the end of the first ripple (when $i=0$ and $j=k_n-1$) is, again using (\ref{eq: rangea}), equal to 
\begin{equation}\label{eq: rangec}\frac{(2+\beta_n-k_n\inv)(1-\alpha_n)}{1+\alpha_n\beta_n}> (2-k_n\inv)(1-\alpha_n).\end{equation}
This  inequality can be obtained directly or by using  Lemma~$1$, since $0<\beta_n<1$ and $\alpha<\frac12$. 
First, suppose first that $q_{n+1}\ge3$, or equivalently $\alpha_n<\frac13$. Then $1-\alpha_n>\frac23$, so the range at this point is greater than $\frac23(2-k_n\inv)$, which is greater than $20/17$ if $k_n>4$. This completes the proof if $q_n\ge3$ for infinitely many values of~$n$ (that is, $\alpha$ in Class~3.).\\
Next, suppose that $\alpha$ is in Class~2.2. 
Then, by (\ref{eq: gamma}),  $\alpha_n=\sqrt2-1$ for all~$n$ sufficiently large and $\beta_n\to\sqrt2-1$ as $n\to\infty$. It is easy to calculate that,  as $n\to\infty$, the range at the end of the first ripple, as given on the left of (\ref{eq: rangec}), approaches $\frac12(1+\sqrt2)>  20/17$.\\
Finally, suppose that $\alpha$ is in Class~2.1. 
Then there are infinitely many values of~$n$ for which $q_{n}=1$ and $q_{n+1}=2$, which means $\beta_n>\frac12$ and $\frac13<\alpha_n<\frac12$. In fact, $\frac13<\alpha_n<\frac37$, since $\alpha_n\inv=2+\alpha_{n+1}$ and $\alpha_{n+1}>\frac13$ since by assumption $q_{n+2}\le 2$. In this case, the range at the end of the first ripple, as given in~(\ref{eq: rangec}), is increasing in~$\alpha_n$ and decreasing in~$\beta_n$, so it attains its minimum value when $\alpha=\frac37$ and $\beta_n=\frac12$, that is
\begin{equation}\frac{(2-k_n\inv+\beta_n)(1-\alpha_n)}{1+\alpha_n\beta_n}>\frac{(2-k_n\inv+\frac12)(1-\frac37)}{1+(\frac37)(\frac12)}=\frac{20}{17}-\frac{8k_n\inv}{17}.\nonumber\end{equation}
By letting $n\to\infty$ through these values of~$n$, we see that the upper limit of the range is not less than~$\frac{20}{17}$.\\
For the lower limit of the range, consider the beginning of the last or only ripple in each wave, where $i=q_{n+1}-1$ and $j=0$. By 
(\ref{eq: rangea}), the range is equal to
\begin{align}\label{eq: ranged} 
\frac{(q_{n+1}+\beta_n)(1-q_{n+1}\alpha_n)}{1+\alpha_n\beta_n}&=\frac{(q_{n+1}+\beta_n)(\alpha_n\inv-q_{n+1})}{\alpha_n\inv+\beta_n}\nonumber\\
&=\frac{(q_{n+1}+\beta_n)\alpha_{n+1}}{q_{n+1}+\alpha_{n+1}+\beta_n}<\alpha_{n+1},\end{align}
so it is sufficient to show that $\alpha_{n+1}<\frac37$ infinitely often.  If~$\alpha$ is in Class~3, then $\alpha_{n+1}<\frac13<\frac37$ infinitely often.
If $\alpha$ is in Class~2.1, then it was shown above for the upper limit that $\alpha_{n+1}<\frac37$ infinitely often. Finally, if $\alpha$ is in Class~2.2, then from some point on $\alpha_n=\sqrt2-1<\frac37$, which completes the proof.
\end{proof} 

\section*{Variance}
In general statistics, variance is the most important measure of dispersion, so it is natural to apply it to the normalized gaps. Since their mean is equal to~$1$, the variance for $m\!+\!1$ normalized gaps is equal to the mean of their squares, minus~$1$. By cancelling $m\!+\!1$, this simplifies to $m\!+\!1$ times the sum of the squares of the original gaps, minus~$1$, that is, 
\begin{equation}
\begin{split}(k_{n-1}\!+\!(i\!+\!1)k_{n}\!+\!j)\big\{(k_n\!-\!j)(\varepsilon_{n}\!-\!i\varepsilon_{n+1})^2+&j(\varepsilon_{n}\!-\!(i\!+\!1)\varepsilon_{n+1})^2\\
&+(k_{n-1}\!+\!ik_n\!+\!j)\varepsilon_{n+1}^2\big\}\,-1\end{split}\nonumber
\end{equation}\begin{equation}
\begin{split}=(k_n\varepsilon_n)^2\Big((\beta_n\!+\!i\!+\!1+jk_n\inv)&\big\{(1\!-\!jk_n\inv)(1\!-\!i\alpha_n)^2\!+\!jk_n\inv(1\!-\!(i\!+\!1)\alpha_n)^2\\
&+(\beta_n\!+\!i\!+\!jk_n\inv)\alpha_n^2\big\}\Big)\,-1.\end{split}\nonumber 
\end{equation}

If we substitute $a=\alpha_n$, $b=1-i\alpha_n$ and $s=\beta_n+i$, then  
\begin{equation}\nonumber as+b=1+\alpha_n\beta_n= (k_n\varepsilon_n)\inv\mbox{ by~(\ref{eq: knepsn}). }
\end{equation}
By also substituting $x=jk_n\inv$ (so $0\le x<1)$, the expression for the variance becomes
\begin{align}
&\frac{(s+1+x)\big((1-x)b^2+x(b-a)^2+(s+x)a^2\big)}{(as+b)^2}-1,
\label{eq: varianceb1}\\
=&\frac{ s(b-a)^2+(a^2(2+3s)-2ab(1+s)+b^2)x-2a(b-a)x^2}{(as+b)^2},
\label{eq: varianceb2}
\end{align}
which is clearly quadratic in~$x$. The variance is continuous from one ripple to the next, in that substituting~$x=1$ in (\ref{eq: varianceb1}) gives the same value as substituting $x=0$ and replacing~$i$ by~$i+1$ (which means~$s$ becomes $s+1$ and~$b$ becomes $b-a$, leaving $as+b$ unchanged). 

As a special case, at the beginning of each ripple $j=x=0$, so~(\ref{eq: varianceb2}) reduces to
\begin{equation}\label{eq: variancea}
\frac{s(b-a)^2}{(as+b)^2}=\frac{(\beta_n+i)(1-(i+1)\alpha_n)^2}{(1+\alpha_n\beta_n)^2}.
\end{equation}
It follows that the variance is also continuous from one wave to the next, because substituting $i=q_{n+1}$ in~(\ref{eq: variancea}) gives the same value as replacing~$n$ by $n+1$ and putting $i=0$. This follows without difficulty from~(\ref{eq: recrela}), (\ref{eq: beteps}) and~(\ref{eq: knepsn}). 
\begin{figure} [thb]
\hspace*{\fill}
\includegraphics[width=0.4\textwidth]{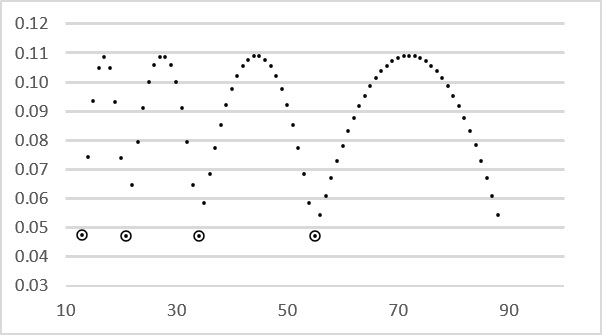}\hfill
\includegraphics[width=0.4\textwidth]{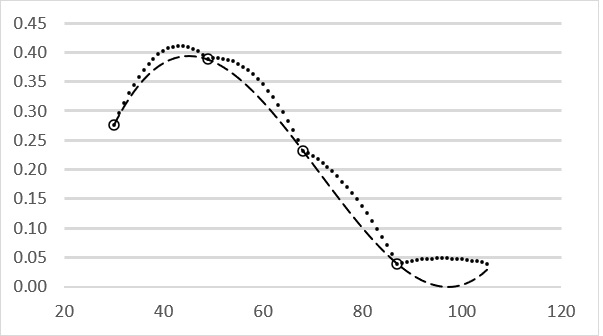}
\hspace*{\fill}
\caption{Variance for (a)~$\alpha=\varphi\inv$ (four waves) and (b)~$\alpha=e\inv$ (four ripples)}
\label{fig: variance}
\end{figure}

In a wave with more than one ripple, the values of the variance at the beginnings of the ripples can be interpolated to a continuous curve by replacing~$i$ by~$i+x$  in~(\ref{eq: variancea}), where~$i$ is the integer part and~$x$ the fractional part of a new variable, so $0\le x<1$. This means that~$s$ is replaced by $s+x$ and~$b$ is replaced by $b-ax$ (which combine to leave the expression $as\!+\!b$ unchanged), giving the interpolated curve  as
\begin{align}
\frac{(s+x)(b-a(x+1))^2}{(as+b)^{2}}
&=\frac{(\beta_n+i+x)(1-(i+x+1)\alpha_n)^2}{(1+\alpha_n\beta_n)^2}.
\label{eq: varinterp}
\end{align}
 The interpolated curve is clearly cubic over the interval $[0,q_{n+1})$, with its maximum occurring near $\frac13q_{n+1}$, its point of inflection near $\frac23q_{n+1}$, and its minimum just below $q_{n+1}$. For illustrative purposes, the interpolated cubic curve is shown dashed ($-\,-\,-$) in Figure~\ref{fig: variance}(b). 

By tedious but straightforward calculation, the difference between the variance~(\ref{eq: varianceb2}) and the interpolated cubic~(\ref{eq: varinterp})  can be simplified to
\begin{equation}\label{eq: vardiff}
a^2x(1-x)(s+1+x)(as+b)^{-2} =\alpha_n^2x(1-x)(\beta_n+i+1+x)(1+\alpha_n\beta_n)^{-2},
\end{equation}
thus showing that the actual variance is never less than the interpolation (since $0\le x<1$) and that the values are equal at the endpoints of each ripple. This is to be expected, since the interpolation omits the type~2 gaps, which do not exist at the endpoints of the ripples.

\begin{theorem}
If $\alpha\asymp\varphi$, then the lower limit of the variance is $(\sqrt5-2)/5\approx 0.047214$  and the upper limit is $(5\sqrt5-9)/20\approx0.109017$.\\
If $\alpha\not\asymp\varphi$, then the lower limit of the variance is at most~$9/196\approx0.045918$ and the upper limit is at least $\frac19\approx 0.111111$.
\end{theorem}
\begin{proof} 
If $\alpha\asymp\varphi$ (Class~1), then $q_n=1$ for all~$n$ sufficiently large, so in the above expressions  $\alpha_n=\varphi\inv$ and $\beta_n\to\varphi\inv$. 
There is only one ripple in the $n$-th wave, so $i=0$, and the minimum value occurs when $j=0$, so from ~(\ref{eq: variancea}) the minimum variance approaches
\begin{equation}\frac{\varphi\inv(1-\varphi)^{-2}}{(1+\varphi^{-2})^2}=\frac{\varphi^{-3}}{5}=\frac{\sqrt5-2}{5},\nonumber\end{equation}
as $n\to\infty$, giving the lower limit. For the upper limit, since $i=0$, it follows that 
\begin{equation}a=\alpha_n=\varphi\inv, \quad b=1, \quad s=\beta_n\to\varphi\inv\mbox{ as }n\to\infty,\nonumber\end{equation}
so as $n\to\infty$, the variance~(\ref{eq: varianceb1}) approaches
\begin{align}
&(\varphi\inv+1+x)\big( 1-x+x(1-\varphi^{-1})^2+(\varphi\inv+x)\varphi^{-2}\big)(1+\varphi^{-2})^{-2}-1\nonumber\\
=&(\varphi+x)\big( 1+\varphi^{-3}+x(-1+\varphi^{-4}+\varphi^{-2})\big)\varphi^2/5-1\nonumber\\
=& \tfrac25\varphi\inv(\varphi+x)(1+\varphi-x)-1,\label{eq: variancelimit}
\end{align}
which has a maximum at $x=\frac12$, the limiting maximum value being  $\tfrac25\varphi\inv(\varphi+\frac12)^2-1=\frac1{20}(5\sqrt5-9)$. The lower limit can also be deduced from~(\ref{eq: variancelimit}) by substituting $x=0$ (or $x=1$, which is the beginning of the next wave). The fast approach to the upper and lower limits is illustrated clearly in Figure~\ref{fig: variance}(a).

If $\alpha$ is not in Class~1, then $q_{n+2}\ge2$ infinitely often. As remarked above, the variance at the beginning of the ripples in the $n$-th wave has a minimum when~$i$ is just less than $q_{n+1}$. Thus, putting $i=q_{n+1}-1$ in~(\ref{eq: variancea}) and using the relations~(\ref{eq: recrela}),~(\ref{eq: beteps}) and~(\ref{eq: knepsn}), the variance at the beginning of the last or only ripple can be expressed in the form
\begin{align}
&\frac{(\beta_n+q_{n+1}-1)(1-q_{n+1}\alpha_n)^2}{(1+\alpha_n\beta_n)^2}= \frac{(\beta_{n+1}\inv-1)(\alpha_n\inv-q_{n+1})^2}{(\alpha_n\inv+\beta_n)^2}\nonumber\\
&=\frac{(\beta_{n+1}\inv-1)\alpha_{n+1}^2}{(\alpha_{n+1}+\beta_{n+1}\inv)^2}
=\frac{\beta_{n+1}(1-\beta_{n+1})}{(1+\alpha_{n+1}\beta_{n+1})^2}\,\alpha_{n+1}^2,
\nonumber
\end{align}
which is clearly less than $\frac14\alpha_{n+1}^2$, since $0<\beta_{n+1}<1$.  Thus, if $\alpha_{n+1}<\frac37$, then the variance at the beginning of the last ripple of the $n$-th wave is less than $9/196$, as required.  If $q_{n+2}\ge3$ infinitely often (Class~3), then $\alpha_{n+1}<\frac13<\frac37$ infinitely often, as required. Otherwise (Classes~2.1 and~2.2), $q_{n+2}\le2$ for all~$n$ sufficiently large, with equality occurring infinitely often. For each such~$n$ with $q_{n+2}=2$ we also have $q_{n+3}\le2<3$, so $\alpha_{n+2}>\frac13$. Since $\alpha_{n+1}\inv=q_{n+2}+\alpha_{n+2}$, it follows that $\alpha_{n+1}\inv>2+\frac13=\frac73$, so again $\alpha_{n+1}<\frac37$, as required.

For the upper limit of the variance, it was shown above that the variance is not less than the cubic interpolation~(\ref{eq: varinterp}), which has a maximum value of
 \begin{equation}\label{eq: variancec}
\frac{4(1+\alpha_n\beta_n-\alpha_n)^3}{27(1+\alpha_n\beta_n)^2}=\frac{4(p_n-1)^3}{27p_n^2}\mbox{, say,}
\end{equation}
where $p_n=\alpha_n\inv+\beta_n=q_{n+1}+\alpha_{n+1}+\beta_n$. A straightforward calculation shows that~(\ref{eq: variancec}) is greater than~$\frac19$, as required, when $p_n>2.808633$ approximately. Since $\alpha\not\asymp\phi$, it follows that $q_n\ge2$ for infinitely many values of~$n$. Since $p_n>q_{n+1}$, it follows that if
 $q_{n+1}\ge3$ infinitely often (Class~3), then the maximum value of the variance during the $n$-th wave is greater than~$\frac19$ infinitely often, as required.  If $q_n=2$ for all~$n$ sufficiently large (Class~2.2), then from some point on $\alpha_n=\sqrt2-1$  and $\beta_n\to\sqrt2-1$ as $n\to\infty$. Thus $p_n\to2\sqrt2\approx2.828427>2.808633$, and the upper limit of the variance is greater than~$\frac19$. Finally, if $q_n=1$ and $q_n=2$ both occur infinitely often (Class~2.1), then there are infinitely many values of~$n$ for which $q_{n+1}=2$ and $q_{n+2}=1$, which implies that $\frac52<\alpha_n\inv<3$. Furthermore, $\beta_n\inv=q_n+\beta_{n-1}$ by~(\ref{eq: beteps}), so $\beta_n\inv\le2+\beta_{n-1}<3$, giving $\beta_n>\frac13$. It follows that $p_n=\alpha_n\inv+\beta_n>\frac52+\frac13\approx2.833333>2.808633$, so the maximum variance on these infinitely many waves is greater than~$\frac19$, which completes the proof. 
 \end{proof} 
 
\section*{Entropy}
\begin{figure} [thb]
\hspace*{\fill}
\includegraphics[width=0.4\textwidth]{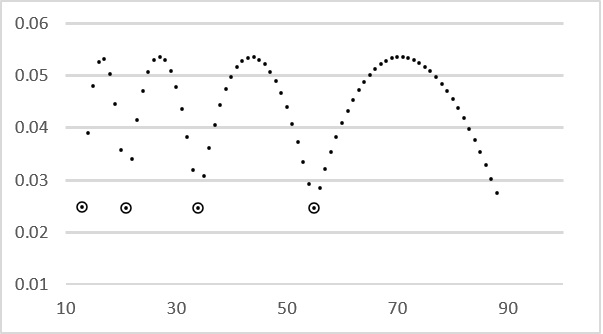}\hfill
\includegraphics[width=0.4\textwidth]{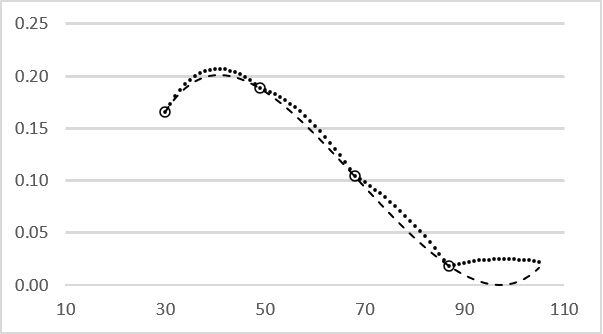}
\hspace*{\fill}
\caption{Entropy shortfall for (a)~$\alpha=\varphi\inv$ (four waves) and (b)~$\alpha=e\inv$ (four ripples)}
\label{fig: entropy} 
\end{figure}

The previous measures of diversity of the normalized gaps treated them as values of a discrete random variable, with probabilities determined by their multiplicities. However, since the original gaps are positive numbers with sum equal to~$1$, they can be treated as probabilities $\{p_1,p_2,\dots,p_{m+1}\}$ themselves. In this situation, the natural measure of diversity is the {\bf entropy} $\sum p_i\log (p_i\inv)$, introduced by Shannon \cite{sha} in the context of communication. The entropy can be thought of as the expectation of the information content or surprise value $\log (p_i\inv)$ of item~$i$, for $i=1,2,\dots,m\!+\!1$. The base of the logarithms merely introduces a scaling factor, and it is convenient here to use natural logarithms, denoted~$\log$. The minimum diversity or maximum uniformity occurs when the items are equiprobable, for which the entropy attains its maximum value $\log(m+1)$. Normalization can therefore be effected by considering the {\bf entropy shortfall} 
\begin{align}
\log(m\!+\!1)+\sum p_i\log p_i&=\log(k_{n-1}\!+\!(i\!+\!1)k_{n}\!+\!j)\nonumber\\
&+(k_n\!-\!j)(\varepsilon_{n}-i\varepsilon_{n+1})\log(\varepsilon_{n}-i\varepsilon_{n+1})+\nonumber\\
&+j(\varepsilon_{n}-(i\!+\!1)\varepsilon_{n+1})\log(\varepsilon_{n}-(i+1)\varepsilon_{n+1})\nonumber\\
&+(k_{n-1}\!+\!ik_n\!+\!j)\varepsilon_{n+1}\log(\varepsilon_{n+1}),\nonumber
\end{align}
which, using the previous substitutions and identities, can with some effort be simplified to 
\begin{align}
-\log(1\!+\!\alpha_n\beta_n)&+\log(i\!+\!1\!+\!\beta_n\!+\!x)\!+\!(1\!+\!\alpha_n\beta_n)\inv\times\nonumber\\
\Big((1\!-\!x)&(1\!-\!i\alpha_n)\log(1\!-\!i\alpha_n)+x(1\!-\!(i\!+\!1)\alpha_n)\log(1\!-\!(i\!+\!1)\alpha_n)\nonumber\\
&+(i\!+\!\beta_n\!+\!x)\alpha_n\log\alpha_n\Big).
\label{eq: entropya}
\end{align}
Like the variance, the entropy shortfall is ``continuous'' at the breaks between ripples and between waves, and the behaviour of the two measures is qualitatively remarkably similar, as illustrated in Figures~\ref{fig: variance}(b) and~\ref{fig: entropy}(b), where the ratio between them varies only about~$5\%$ either way over the full wave of four ripples. 

\begin{theorem} If $\alpha\asymp\varphi$, then the lower limit of the entropy shortfall is $\frac12(3+\frac1{\sqrt5})\log\varphi-\frac12\log5\approx 0.024701$  and the upper limit is 
$\frac{2}{\sqrt5}\varphi^2\log\varphi-\tfrac12\log5-\log(\log\varphi)-1 \approx0.053554$.
\end{theorem}
\begin{proof}
If $\alpha\asymp\varphi$ (Class~1), then $q_n=1$ for all~$n$ sufficiently large, so there is only one ripple in the $n$-th wave and in the above expressions $i=0$, while $\alpha_n=\varphi\inv$ and $\beta_n\to\varphi\inv$ as $n\to\infty$. Thus the entropy shortfall~(\ref{eq: entropya}) approaches the expression
\begin{align}
-&\log(1+\varphi^{-2})+\log(1+\varphi\inv+x)\nonumber\\
+&(1+\varphi^{-2})\inv\Big(x(1-\varphi\inv)\log(1-\varphi\inv)+(x+\varphi\inv)\varphi\inv\log(\varphi\inv)   \Big)\nonumber\\
=&\log\frac{\varphi}{\sqrt5}+\log(\varphi+x)+\frac{\varphi}{\sqrt5}\Big(x\varphi^{-2}\log(\varphi^{-2})+(x+\varphi\inv)\varphi\inv\log(\varphi\inv)   \Big)\nonumber\\
=&\frac{\varphi}{\sqrt5}\log(\varphi)-\tfrac12\log5+\log(\varphi+x)-x\log\varphi.
\label{eq: entropyb}
\end{align}
The limiting expression (\ref{eq: entropyb}) has its minimum value at the beginning of the wave, when $x=0$, and also when $x=1$, which is the beginning of the next wave. This minimum value simplifies to $\frac12(3+\frac1{\sqrt5})\log\varphi-\frac12\log5$, which confirms the lower limit of the entropy shortfall. For the upper limit, note that the derivative of the limiting expression~(\ref{eq: entropyb}) is equal to $(\varphi+x)\inv-\log\varphi$, so the maximum turning point occurs when $x=(\log\varphi)\inv-\varphi\approx0.460053$, between~$0$ and~$1$, and the value of (\ref{eq: entropyb}) at the turning point reduces to $\frac{2}{\sqrt5}\varphi^2\log\varphi-\tfrac12\log5-\log(\log\varphi)-1$, confirming the upper limit.
\end{proof}

Determining the upper and lower limits of the entropy shortfall when $\alpha\not\asymp\varphi$ (Classes~2 and~3) seems intractable, since elementary calculus, which succeeded with Class~1, requires solution of a transcendental equation when $i>0$.

\section*{Packing Efficiency}
In~\cite{ridip}, independently of the work of Caroline Series in~\cite{ser},  the action of an extension of the modular group~$\Gamma$
on the hyperbolic geometry of the upper half-plane~$\mathbb H$ was investigated, in order to describe the packing efficiency of idealized phyllotactic patterns. It was shown that the vertical line from~$(i\infty,\alpha_0)$  transforms into a sequence of Euclidean arcs of radius $\frac12(\alpha_n\inv+\beta_n)$ in the fundamental region~$\mathcal F$. (Using the extension of~$\Gamma$ merely halved the fundamental region, without altering the arcs.) In general, the $n$-th wave starts with an inversion 
followed by $q_{n+1}$ shifts. Then, since 
 $\alpha_n\inv+\beta_n= \alpha_{n+1}+\beta_{n+1}\inv$ by~(\ref{eq: alpinvbet}), 
another inversion transforms the circle into one of radius  $\frac12(\alpha_{n+1}\inv+\beta_{n+1})$ to start the $(n+1)$-th wave. In certain cases (see \cite{ridip}, Lemma~3, p~20), each inversion may be preceded by an extra shift and followed by the inverse shift. 

Packing efficiency was measured by the imaginary parts of the points $z=x+iy$ on the arcs in the fundamental region, and, although continuous and not determined by the gaps, it also provides a measure of dispersion. During the $n$-th wave, the least value of the imaginary part
occurs at the initial inversion (on a unit circle) and the greatest value is the radius of the arcs, namely $\frac12(\alpha_n\inv+\beta_n)$. It follows easily that if $\alpha\asymp \phi$ (Class~1), then the lower and upper limits are respectively~$1$ and $\frac12\sqrt5\approx1.118034$. By arguments similar to those in the proofs above, it can be shown that the upper limit for $\alpha\not\asymp \phi$ is at least $\frac54=1.25$ (for appropriate $\alpha$ in class~$2.1$). The lower limit, however, is not necessarily strictly less than~$1$: for any positive integer~$d$, if $\alpha_n =d$ for all~$n$ sufficiently large, as in~(\ref{eq: gamma}), then the lower limit of the imaginary part is equal to~$1$, the same value as for $\alpha\asymp\varphi$. This is because the arcs in the fundamental region approach arcs of the circles $y^2=(\beta\pm x)(\beta\inv\mp x)=-x^2\pm dx+1$, which pass through the point~$z=i$. This is clearly the largest possible value for all irrational numbers~$\alpha$, since the inversion at the beginning of each wave takes place on the unit circle or a translation of it.

\section*{Conclusion}
The following table  summarises the approximate numerical values of the results obtained. 
Further work may be able to fill in the blanks, improve the bounds containing inequalities, or extend the work of Stier by finding suprema or infima of the different measures, rather than just the upper and lower limits.
\begin{center}
\begin{tabular}{|l|c||c|c||c|}
\hline
&$\alpha\not\asymp\varphi$&\multicolumn{2}{c||}{$\alpha\asymp\varphi$ }&$\alpha\not\asymp\varphi$\\
&$\sup_\alpha(\liminf_n)$&$\liminf_n$&$\limsup_n$&$\inf_\alpha(\limsup_n)$\\\hline
Discrepancy&$\le 1.207107$&$ =1.170820$  &$= 1.894427$  &$>2$   \\\hline
Range&$\le0.428571$  &$=0.447214$  &$ =1.170820$  &$\ge1.176471$   \\\hline
Variance&$\le0.045918$  & $ =0.047214$ &$=0.109017$  &$\ge0.111111$   \\\hline
Entropy &&&&\\
\quad shortfall&  &$ =0.024701$  &$=0.053554$  &   \\\hline
Imaginary&&&&\\
\quad part&$=1$ &$=1$  &$=1.118034$  &$\ge1.25$    \\\hline
\end{tabular}
\end{center}

\section*{Acknowledgements}
I would like to express my thanks to Peter Sarnak for introducing me to discrepancy and to the work of Mozzochi and Stier, and also to Willem Conradie for technical assistance.

\end{document}